\documentclass[11pt]{amsart}
\usepackage[margin=1.15in]{geometry}
\usepackage{amsmath,amssymb,amsthm,mathtools}
\usepackage{enumitem}
\usepackage[hidelinks]{hyperref}
\usepackage{booktabs}

\newtheorem{theorem}{Theorem}[section]
\newtheorem{proposition}[theorem]{Proposition}
\newtheorem{lemma}[theorem]{Lemma}
\newtheorem{corollary}[theorem]{Corollary}
\newtheorem{conjecture}[theorem]{Conjecture}
\newtheorem*{maintheorem}{Main Theorem}
\theoremstyle{definition}
\newtheorem{definition}[theorem]{Definition}
\newtheorem{example}[theorem]{Example}
\theoremstyle{remark}
\newtheorem{remark}[theorem]{Remark}

\numberwithin{equation}{section}

\newcommand{\Z}{\mathbf{Z}}
\newcommand{\Q}{\mathbf{Q}}
\newcommand{\R}{\mathbf{R}}
\newcommand{\C}{\mathbf{C}}

\newcommand{\HH}{\mathbf{H}}
\newcommand{\SL}{\mathrm{SL}}

\newcommand{\sgn}{\operatorname{sign}}
\newcommand{\tr}{\operatorname{tr}}
\newcommand{\mat}[4]{\begin{psmallmatrix}#1&#2\\#3&#4\end{psmallmatrix}}
\newcommand{\Yq}{\mathcal{Y}_q}

\newcommand{\eps}{\varepsilon}
\newcommand{\Nq}{N_q}
\newcommand{\Lq}{L_q}
\newcommand{\cA}{\mathcal{A}}
\newcommand{\cO}{\mathcal{O}}
\newcommand{\jac}[2]{\left(\tfrac{#1}{#2}\right)}
\newcommand{\funcdef}[5]{#1:\left\{\begin{array}{lcl}#2&\rightarrow &#3\\ #4&\mapsto &#5\end{array}\right.}

\begin{document}

\title{The values of Dedekind sums: a proof of Girstmair's conjecture}

\author{Alessandro L\"ageler}
\email{lageleralessandro@gmail.com}


\begin{abstract}
Let $S(d, c)=12\,s(d, c)$ be the normalized Dedekind sum. K. Girstmair showed that if $S(d, c)=k/q$ with $\gcd(k,q)=1$, then $k$ satisfies certain congruences modulo $3$ and $8$ determined by $q$, and he conjectured that these are the only restrictions. M. Kural proved the conjecture for even $q$ and for odd squares divisible by $3$ or $5$. We prove it for all $q$.
\end{abstract}

\maketitle

\section{Introduction}\label{sec:intro}

\subsection{Dedekind sums and their values}
For an integer $d$ and a positive integer $c$ with $\gcd(d, c)=1$, the classical Dedekind sum is
$$
s(d, c)=\sum_{k=1}^{c}\left(\left(\frac kc\right)\right)\left(\left(\frac{dk}{c}\right)\right),\qquad
((x))=\begin{cases}x-\lfloor x\rfloor-\tfrac12,& x\notin\Z,\\ 0,& x\in\Z.\end{cases}
$$
Dedekind introduced these sums to describe how $\log\eta$ transforms under the modular group $\SL_2(\Z)$. Since then, Dedekind sums appeared in many places: class numbers, lattice point counting, the signature defect of torus bundles, and the topology of the modular group; see H. Rademacher and E. Grosswald \cite{RG} for the classical theory, and M. Atiyah \cite{Atiyah} as well as R. Kirby and P. Melvin \cite{KM} for the topological side. It is convenient to work with the \emph{normalized Dedekind sum}
\[
S(d,c)=12\,s(d,c).
\]

Much is known about the distribution of these values. D. Hickerson \cite{Hickerson} showed that the values of $S(d, c)$ are dense in $\R$, I. Vardi \cite{Vardi} proved that $S(d, c)$ equidistribute mod $1$, and K. Girstmair \cite{GirFrac} showed that every rational number in $[0,1)$ is the fractional part of some $S(d, c)$. Yet the basic question asked by H. Rademacher and E. Grosswald \cite[p. 28]{RG} stayed open: \emph{which rational numbers are values of normalized Dedekind sums?} This paper answers it.

\subsection{Girstmair's conjecture}
Write a value as $S(d, c)=k/q$ with $q\ge1$ and $\gcd(k,q)=1$. The only integer value is $0$, so the case $q=1$ is settled \cite[p. 36]{RG}. K. Girstmair \cite{Gir17} proved three results for $q\ge2$:
\begin{enumerate}[label=(\roman*)]
\item The reduced denominator of $S(d,c)$ is $q=c/\gcd(c,d^2+1)$.
\item The set of numerators $k$ belonging to a fixed $q$ is a union of residue classes modulo $q(q^2-1)$.
\item The numerators satisfy the following congruences:
\end{enumerate}

\begin{conjecture}[Girstmair \cite{Gir17}]\label{conj:G}
Let $q\ge2$ and let $k$ be an integer with $\gcd(k,q)=1$. Then $k/q$ is the value of a normalized Dedekind sum if and only if
\begin{enumerate}[label=(\alph*)]
\item $3\mid k$ if $3\nmid q$, and
\item if $q$ is odd, then
\[
k\equiv\begin{cases} 2 \pmod 4, & q\equiv 3\pmod 4,\\ 0\pmod 8, & q \text{ is a square},\\ 0\pmod 4, & \text{otherwise}.\end{cases}
\]
\end{enumerate}
\end{conjecture}

Girstmair proved that (a) and (b) are necessary and verified sufficiency for $q\le 60$ by computer. M. Kural \cite{Kural} proved sufficiency when $q$ is even and when $q$ is an odd square divisible by $3$ or $5$, and checked $q\le 200$ by computer. He also reduced the conjecture to an existence problem, which he left open together with several further conjectures.

\begin{maintheorem}
Girstmair's conjecture holds for every $q\ge2$. In other words, a rational number $k/q$ in lowest terms with $q\geq 2$ is the value of a normalized Dedekind sum if and only if $k$ satisfies conditions (a) and (b).
\end{maintheorem}

Together with the case $q=1$, this determines the set $\{S(d, c) : \gcd(d, c) = 1\}$ completely.

\subsection{The idea of the proof}
The Dedekind eta function $\eta(z)=e(z/24)\prod_{n\ge1}\big(1-e(nz)\big)$ is a modular form of weight $\frac12$ whose multiplier system consists of $24$-th roots of unity; its $24$-th power is the discriminant $\Delta$. Dedekind sums describe this multiplier: for $A=\mat abcd\in\SL_2(\Z)$ with $c>0$,
\begin{equation}\label{inteq}
\log\eta(A.z)=\log\eta(z)+\tfrac12\log\tfrac{cz+d}{i}+\frac{\pi i}{12}\,\Phi(A),\qquad \Phi(A)=\frac{a+d}{c}-S(d,c),
\end{equation}
where $\log\eta$ is the logarithm given by the product and $\Phi$ is the Dedekind symbol (see \ref{P5}). Conditions (a) and (b) are congruences modulo $3$ and $8$, i.e.\ modulo $24$. The conjecture therefore says that the eta multiplier is the \emph{only} obstruction to the values of Dedekind sums. The proof makes this precise by expressing these values through a single eta quotient.

By Girstmair's theorem (Theorem \ref{thm:G-denominator}), the values with reduced denominator $q$ are the numbers $S(d,qc)$ with $c\mid d^2+1$. For such pairs $S(d,c)=0$, so $\eta$ itself does not see these values; they come from the factor $q$ in the modulus. This factor is produced by $\eta(z/q)$: if $A\in\Gamma^0(q)$, then $\frac{A.z}{q}=A'.\frac zq$ with $A'=\mat{a}{b/q}{qc}{d}\in\SL_2(\Z)$, so by \eqref{inteq} the multiplier of $\eta(z/q)$ under $A$ involves $S(d,qc)$.

The Dedekind symbol is not a homomorphism, only a quasi-morphism. The defect comes from the factor $\frac12\log\frac{cz+d}{i}$ of weight $\frac12$. It disappears for the quotient $G(z)=\eta(z)/\eta(z/q)$, since $\eta(z)$ and $\eta(z/q)$ have the same automorphy factor $cz+d$ under $A\in\Gamma^0(q)$. Thus $G$ has weight $0$ on $\Gamma^0(q)$, and
\[
\log G(A.z)-\log G(z)=\frac{\pi i}{12}\,\eps(A),\qquad \eps(A)=\Phi(A)-\Phi(A').
\]
As the multiplier of a function of weight $0$, $\eps$ is a homomorphism $\Gamma^0(q)\to\Z$. It is the analogue for $\Gamma^0(q)$ of the Dedekind--Rademacher homomorphism on $\Gamma_0(p)$ that appears in B. Mazur's work on the Eisenstein ideal \cite{Mazur}. That homomorphism encodes the periods of the Eisenstein series $d\log\big(\Delta(pz)/\Delta(z)\big)$; here $G^{24}=\Delta(z)/\Delta(z/q)$ plays this role. For the closely related Rademacher symbol in topology, see M. Atiyah \cite{Atiyah}, R. Kirby and P. Melvin \cite{KM}, and W. Duke, \"O. Imamo\=glu and \'A. T\'oth \cite{DIT}.

The values with denominator $q$ are values of $\eps$, but not on a subgroup. In Section \ref{sec:framework} we show that they are the numbers $S(d,qc)=\eps(Y)-\frac{q-1}{q}\,m$, where $Y=T^mE\in\Gamma^0(q)$ has lower row $(c,d)$, $E$ is elliptic of order $4$ and $\gcd(m,q)=1$. Such $Y$ are typically hyperbolic, so $\eps(Y)$ is a period of $G$ rather than a value. However, the identity $\log G(Y.z)-\log G(z)=\frac{\pi i}{12}\eps(Y)$ holds for every $z\in\HH$, and at the fixed point $z_E=\frac{i-d}{c}$ of $E$ the matrix $Y$ acts as the translation $z\mapsto z+m$. So the period becomes the difference $\log G(z_E+m)-\log G(z_E)$. In this difference $\eta(z)$ cancels, and we obtain
\[
S(d,qc)=\frac mq+\frac{12}{\pi i}\log F_m(z_E),\qquad F_m(z)=\frac{\eta(z/q)}{\eta\big((z+m)/q\big)}.
\]
Thus the values of Dedekind sums with denominator $q$ are values of $\log F_m$ at CM points; the integer $m$ is the residue of the numerator modulo $q$.

The question ``which numerators occur?'' becomes ``which values does $\log F_m$ take at these CM points?''. The symmetry group of $F_m$ is the split Cartan subgroup $H_m=\Gamma^0(q)\cap T^{-m}\Gamma^0(q)T^m$ of level $q$: it consists of the matrices under which both $\eta(z/q)$ and $\eta((z+m)/q)$ transform by integral matrices. Its elements permute the CM points and change $\log F_m$ by its multiplier, so the values that occur are governed by the image of this multiplier (Section \ref{sec:framework}). The eta multiplier only allows certain values, which is reflected in Girstmair's necessary conditions; the conjecture says that the multiplier of $F_m$ is as large as possible.

For some $q$, parabolic elements of $H_m$ already produce enough values (Section \ref{sec:kural}); this recovers and extends Kural's results. In general the elements we need are hyperbolic, and we do not know how to write them down. Instead we argue with functions. If the multiplier of $F_m$ on $\Gamma(q)$ only took values in $g\Z$ with $g\nmid 24$, then a $g$-th root of $F_m^{24}$ would be a modular unit on $\Gamma(q)$. This is the mechanism by which A. P. Ogg determined the order of the cuspidal divisor class $(0)-(\infty)$ on $X_0(p)$, by deciding which roots of $\Delta(z)/\Delta(pz)$ are modular functions on $\Gamma_0(p)$ \cite{Ogg}. Modular functions for congruence subgroups whose Fourier coefficients are algebraic have bounded denominators, and this forces the coefficients of this root, normalized to have constant term $1$, to be algebraic integers. But its coefficient of $e(z/q)$ is $\frac{24}{g}(\zeta^m-1)$ with $\zeta=e(1/q)$, which is not integral at the primes dividing $g$ (Sections \ref{sec:eta} and \ref{sec:proof}).

\subsection*{Notation}
Throughout, $q\ge2$ is an integer, $\Nq=q^2-1$, and $\Lq=\gcd(24,\Nq)$. Matrices act on the upper half-plane $\HH$ by M\"obius transformations, and $c_A$ denotes the lower-left entry of $A$. We write
\[
T=\mat1101,\quad D_q=\mat q001,\quad \Gamma^0(q)=\Big\{\mat abcd\in\SL_2(\Z): b \equiv 0 \pmod q \Big\},
\]
and $\Gamma(q)$ for the principal congruence subgroup. Finally, $e(x)=e^{2\pi i x}$.

\section{Preliminaries}\label{sec:prelim}

\subsection{Dedekind sums}
We use the following classical facts about Dedekind sums; see \cite[Ch. 2--3]{RG}. Let $\gcd(d,c)=1$ and $c\geq1$.
\begin{enumerate}[label=(D\arabic*)]
\item\label{D1} $S(d,c)$ depends only on $d \pmod c$. Moreover $S(-d,c)=-S(d,c)$, and $S(d^{-1},c)=S(d,c)$ whenever $dd^{-1}\equiv1\pmod c$.
\item\label{D2} $c\,S(d, c) \in \Z$ \cite[p. 27, Thm. 2]{RG}.
\item\label{D3} If $d^2\equiv-1\pmod c$, then $S(d,c)=0$ (by \ref{D1}).
\item\label{D4} (Reciprocity) For $d,c\ge1$: $S(d,c)+S(c,d)=\frac dc+\frac cd+\frac1{cd}-3$.
\item\label{D5} (Dedekind's congruence) If $c$ is odd, then $c\,S(d,c)\equiv c+1-2\jac dc\pmod 8$, where $\jac dc$ is the Jacobi symbol \cite[p. 34, (42)]{RG}.
\end{enumerate}

\subsection{The Dedekind symbol}
For $A=\mat abcd\in\SL_2(\Z)$ put
\begin{equation}\label{eq:Phi}
\Phi(A)=\begin{cases} b/d, & c=0,\\[2pt] \dfrac{a+d}{c}-\sgn(c)\,S(d,|c|), & c\neq0.\end{cases}
\end{equation}

The function $\Phi$ has the following properties.
\begin{enumerate}[label=($\Phi$\arabic*)]
\item\label{P1} $\Phi(A)\in\Z$ for all $A\in\SL_2(\Z)$.
\item\label{P2} $\Phi(AB)=\Phi(A)+\Phi(B)-3\,\sgn\big(c_A\,c_B\,c_{AB}\big)$, where $\sgn(0)=0$.
\item\label{P3} $\Phi(-A)=\Phi(A)$, and $\Phi(T^nA)=\Phi(AT^n)=\Phi(A)+n$ for $n\in\Z$.
\item\label{P4} The function $\Psi(A)=\Phi(A)-3\,\sgn\big(c(a+d)\big)$ is constant on conjugacy classes of $\SL_2(\Z)$, and $\Psi(T^n)=n$.
\item\label{P5} Let $\log\eta(z)=\frac{\pi iz}{12}+\sum_{n\ge1}\log\big(1-e(n z)\big)$ with principal logarithms. The function $\log \eta$ is a holomorphic logarithm of the nowhere-vanishing holomorphic function $\eta$ on $\HH$. If $c>0$, then
\[
\log\eta(Az)=\log\eta(z)+\tfrac12\log\frac{cz+d}{i}+\frac{\pi i}{12}\,\Phi(A),
\]
with the principal branch of $\log\frac{cz+d}{i}$. Moreover $\log\eta(z+n)=\log\eta(z)+\frac{\pi i n}{12}$.
\end{enumerate}

For \ref{P1}, \ref{P2} and \ref{P5} see \cite[Ch. 4]{RG} and \cite{Rad56}; \ref{P5} is the classical transformation formula of $\log\eta$, rewritten using \eqref{eq:Phi}. The conjugation invariance \ref{P4} is due to H. Rademacher \cite{Rad56}. Property \ref{P3} follows directly from \eqref{eq:Phi} and \ref{D1}. The last claim in \ref{P5} is immediate from the series.

The function $\Phi$ is a quasi-morphism, not a homomorphism. Section \ref{sec:framework} turns it into homomorphisms on congruence subgroups.

\subsection{Girstmair's results}
We use three results of K. Girstmair \cite{Gir17}: the first identifies the reduced denominator of $S(d,c)$, the second shows that only residue classes modulo $q(q^2-1)$ matter, and the third gives the necessary conditions.

\begin{theorem}[Girstmair, {\cite[Thm. 3]{Gir17}}]\label{thm:G-denominator}
Let $\gcd(d, c)=1$ with $c\ge1$, and let $q\ge1$. Then $S(d, c)=k/q$ with $\gcd(k,q)=1$ if and only if $c=q(d^2+1)/t$ for a positive divisor $t$ of $d^2+1$ with $\gcd(t,q)=1$. Equivalently, $q=c/\gcd(c,d^2+1)$.
\end{theorem}

\begin{theorem}[Girstmair, {\cite[Thm. 1]{Gir17}}]\label{thm:G-periodic}
Let $\gcd(k,q)=1$. If $k/q$ is the value of a normalized Dedekind sum, then so is $k'/q$ for every $k'\equiv k\pmod{q(q^2-1)}$.
\end{theorem}

\begin{theorem}[Girstmair, {\cite[Props. 1, 2]{Gir17}}]\label{thm:G-necessary}
If $k/q$ with $\gcd(k,q)=1$ and $q\ge2$ is the value of a normalized Dedekind sum, then $k$ satisfies conditions (a) and (b) of Conjecture \ref{conj:G}.
\end{theorem}

Let $\cA_q$ be the set of integers $k$ that are coprime to $q$ and satisfy (a) and (b). For a unit $r\in(\Z/q\Z)^\times$ put $\cA_q(r)=\{k\in\cA_q: k\equiv r\pmod q\}$. Recall $\Lq=\gcd(24,q^2-1)$. The next lemma records the shape of these sets: for a fixed residue modulo $q$, the allowed numerators form one or two residue classes modulo $q\Lq$.

\begin{lemma}\label{lem:allowed}
Whether an integer $k$ satisfies (a) and (b) depends only on $k \bmod \Lq$.
More precisely, let $r$ be a unit modulo $q$.
\begin{enumerate}[label=(\roman*)]
\item If $q$ is even, or $q$ is an odd square, there is an integer $k'$ such that
\[
\cA_q(r)=\{k\in\Z:\ k\equiv k'\pmod{q\Lq}\}.
\]
\item If $q$ is odd and not a square, there are integers $k',k''$ with
\[
k'\equiv k''\equiv r\pmod q,\qquad k''\equiv k'+\tfrac{\Lq}{2}\pmod{\Lq},
\]
such that
\[
\cA_q(r)=\{k\in\Z:\ k\equiv k'\pmod{q\Lq}\}\ \cup\ \{k\in\Z:\ k\equiv k''\pmod{q\Lq}\}.
\]
These two residue classes are distinct.
\end{enumerate}
\end{lemma}

\begin{proof}
Note that $3\nmid q$ if and only if $3\mid\Nq$. If $q$ is even, then $\Nq$ is odd; if $q=2q'+1$ is odd, then $\Nq=4q'(q'+1)$ is divisible by $8$. Hence $\Lq=\ell_3\,\ell_8$ with
\[
\ell_3=\begin{cases}3,&3\nmid q,\\1,&3\mid q,\end{cases}\qquad
\ell_8=\begin{cases}8,&q\text{ odd},\\1,&q\text{ even}.\end{cases}
\]
Condition (a) of Girstmair's conjecture is imposed exactly when $3\nmid q$ and is a condition on $k\bmod 3$; condition (b) is imposed exactly when $q$ is odd and is a condition on $k\bmod 8$. So whether $k$ satisfies (a) and (b) depends only on $k\bmod\Lq$. Let $K_q\subseteq\Z/\Lq\Z$ be the set of residues that satisfy the conditions. Since $\Lq\mid\Nq$ and $\gcd(q,\Nq)=1$, we have $\gcd(q,\Lq)=1$, and by the Chinese remainder theorem
\[
\cA_q(r)=\{k\in\Z:\ k\equiv r \ (\mathrm{mod}\ q),\ k\bmod\Lq\in K_q\}
\]
is a union of $\#K_q$ residue classes modulo $q\Lq$.

By the Chinese remainder theorem again, $\Z/\Lq\Z\cong\Z/\ell_3\Z\times\Z/\ell_8\Z$, and the two conditions can be treated separately. Modulo $\ell_3$, condition (a) allows exactly the residue $0$. Modulo $\ell_8$, condition (b) allows $\{0\}$ if $q$ is even or an odd square, $\{2,6\}$ if $q\equiv3\pmod4$, and $\{0,4\}$ if $q\equiv1\pmod4$ is not a square. Hence $K_q=\{0\}$ in case (i). In case (ii) $K_q$ has two elements which agree modulo $\ell_3$ and differ by $4=\ell_8/2$ modulo $\ell_8$; thus they differ by $\Lq/2$ modulo $\Lq$, and in particular are distinct.
\end{proof}

\section{The framework}\label{sec:framework}

\subsection{\texorpdfstring{A homomorphism on $\Gamma^0(q)$}{A homomorphism on Gamma0(q)}}
For $Y=\mat abcd\in\Gamma^0(q)$ put
\[
Y'=D_q^{-1}YD_q=\mat{a}{b/q}{qc}{d}\in\SL_2(\Z)
\]
and define \begin{equation} \label{epsdef}
    \funcdef{\eps}{\Gamma^0(q)}{\Z}{Y}{\Phi(Y) - \Phi(Y').}
\end{equation}

The map $\eps$ is well-defined by \ref{P1}. It is easy to see that $Y \mapsto Y'$ is a homomorphism and that $c_{Y'} = qc_Y$, so $\mathrm{sgn} (c_{Y'})=\mathrm{sgn} (c_Y)$ as $q>0$. By \ref{P2}, we see that $\eps$ is a homomorphism.

\begin{remark}
In the language of modular forms, the Dedekind symbol $\Phi$ is the period map of the weight-$2$ Eisenstein series $E_2$, by \ref{P5}. Then $\eps$ is, up to normalization, the period homomorphism of $E_2(\tau)-\frac1qE_2(\tau/q)$, a holomorphic modular form of weight $2$ on $\Gamma^0(q)$. For prime level, the analogous homomorphism on $\Gamma_0(p)$ is Mazur's Dedekind--Rademacher homomorphism \cite{Mazur}. We will not need this interpretation, but it explains why $\eps$ is a homomorphism.
\end{remark}

\subsection{\texorpdfstring{Values with denominator $q$ as matrices}{Values with denominator q as matrices}}
Next we express the values with denominator $q$ through $\eps$. By Girstmair's denominator theorem they come from matrices whose lower-left entry divides the trace, which leads to the following definition.

\begin{definition}\label{def:Yq}
Let $\Yq$ be the set of $Y=\mat abcd\in\Gamma^0(q)$ with $c>0$, $c\mid a+d$ and $\gcd\big(m(Y),q\big)=1$, where $m(Y)=(a+d)/c$. For $Y\in\Yq$ put
\[
k(Y)=q\,\eps(Y)-(q-1)\,m(Y)\in\Z.
\]
\end{definition}

\begin{proposition}\label{prop:values}
\leavevmode
\begin{enumerate}[label=(\roman*)]
\item For $Y=\mat abcd\in\Yq$ we have $q\,S(d,qc)=k(Y)$. Moreover $k(Y)\equiv m(Y)\pmod q$, so $S(d,qc)=k(Y)/q$ in lowest terms.
\item Conversely, let $q\ge2$ and let $k/q$ in lowest terms be a value $S\left(d,c\right)$. Then there is $Y\in\Yq$ with $k(Y)=k$ and with lower-right entry $d$. Moreover, for $t = \frac{q(d^2 + 1)}{c} \in \Z$ as in Theorem \ref{thm:G-denominator}, we have $m(Y) \cdot d \equiv t \pmod q$.
\end{enumerate}
\end{proposition}

\begin{proof}
Note that $d^2 \equiv d^2 - (a + d)d \equiv -ad \equiv -1 \pmod c$, as $c \mid (a + d)$ and $ad \equiv 1 \bmod c$. So $S(d, c) = 0$ by \ref{D3}, and $\Phi(Y) = m(Y)$. By definition, we get $\Phi(Y') = \frac{m(Y)}{q} - S(d, qc)$ and $\eps(Y) = m(Y) - \frac{m(Y)}{q} + S(d, qc)$. Thus, $qS(d, qc) = q\eps(Y) - (q - 1) m(Y) = k(Y)$. As $k(Y)$ is congruent to $m(Y)$ modulo $q$, it is coprime to $q$ (again, by definition). This proves the first claim.

By Theorem \ref{thm:G-denominator}, there exists a positive $t$, coprime to $q$, such that $c=q \frac{d^2 + 1}{t} > 0$. Since $\gcd(d,c)=1$, we also have $\gcd(d,q)=1$. Let $E=\mat{-d}{-t}{\frac{d^2 + 1}{t}}{d}$, which is an elliptic element in $\SL_2(\Z)$. Choose $m\in\Z$ with $md\equiv t\pmod q$; then $m$ is a unit modulo $q$. The matrix $Y=T^mE=\mat{-d+m\frac{d^2 + 1}{t}}{-t+md}{\frac{d^2 + 1}{t}}{d}$ lies in $\Gamma^0(q)$, satisfies $c_Y = \frac{d^2 + 1}{t} > 0$ and $\tr (Y)=m\frac{d^2 + 1}{t}$. Since $m(Y) = m$ is a unit modulo $q$, the matrix $Y$ lies in $\Yq$. By the first part of the claim, $k(Y)=qS\left(d,q\frac{d^2 + 1}{t}\right)=qS(d,c)=k$.
\end{proof}

\begin{remark}\label{rem:elliptic}
Every $Y\in\Yq$ has the form $T^{m}E$ with $m=m(Y)$ and $E=T^{-m}Y$ of trace $0$, i.e.\ $E$ is elliptic of order $4$. So the values with denominator $q$ are parametrized by translates of elliptic elements of order $4$ that lie in $\Gamma^0(q)$.
\end{remark}

\subsection{\texorpdfstring{The split Cartan group $H_m$ and the homomorphism $\delta_m$}{The split Cartan group and the homomorphism delta\_m}}
The set $\Yq$ is not a group, so the fact that $\eps$ is a homomorphism does not yet tell us which values $k(Y)$ takes. We therefore look for symmetries that move within $\Yq$ while keeping $m(Y)$ fixed. Fix an integer $m$ coprime to $q$ and put
\begin{equation}
    H_m=\Gamma^0(q)\cap T^{-m}\Gamma^0(q)\,T^{m}
\end{equation}
and \begin{equation} \label{deltadef}
    \funcdef{\delta_m}{H_m}{\Z}{M}{\eps(T^mMT^{-m})-\eps(M)}
\end{equation}
with $\eps$ defined in (\ref{epsdef}). As $\eps$ is a homomorphism, so is $\delta_m$. It is easy to see that the map $\delta_m$ is invariant under replacing $m$ by $m + q$, i.e.\ it only depends on the residue class of $m$ modulo $q$. Since $\varepsilon(-I) = \Phi(-I) - \Phi(-I) = 0$, we also have $\delta_m(-M) = \delta_m(M)$.

\begin{remark}
Reduced modulo $q$, $H_m$ is the pointwise stabilizer of the two points $[0:1]$ and $[-m:1]$ of $\mathbb P^1(\Z/q\Z)$, i.e.\ a split Cartan subgroup. It contains $\Gamma(q)$.
\end{remark}

\begin{lemma}\label{lem:delta}
\leavevmode
\begin{enumerate}[label=(\roman*)]
\item For $R_{m, q}=\mat1{m/q}01\in\SL_2(\Q)$ we have $\delta_m(M)=\Phi(M')-\Phi(R_{m, q}M' R_{m, q}^{-1})$.
\item If $M=\mat abcd\in H_m$ with $c>0$, then $\delta_m(M)=S(d-mc,qc)-S(d,qc)$.
\end{enumerate}
\end{lemma}

\begin{proof}
By \ref{P3}, we have $\Phi(T^mMT^{-m})=\Phi(M)$. Moreover, since $D_q^{-1}T^mD_q=R_{m, q}$, we have $(T^mMT^{-m})'=R_{m, q}M'R_{m, q}^{-1}$. Substitute both into the definition to arrive at the first claim.

The matrices $M'$ and $R_{m, q}M' R_{m, q}^{-1}$ have the same trace and the same lower-left entry $qc$. Their lower-right entries are $d$ and $d-mc$. Now apply \eqref{eq:Phi} to the first claim to get the second claim.
\end{proof}

\begin{proposition}\label{prop:coset}
Let $Y_0\in\Yq$ with $m(Y_0)=m$, and let $M\in H_m$. Then
\[
Y_M=(T^mMT^{-m})\,Y_0\,M^{-1}\in\Yq,\qquad m(Y_M)=m,\qquad k(Y_M)=k(Y_0)+q\,\delta_m(M).
\]
\end{proposition}

\begin{proof}
All factors $T^mMT^{-m}$, $Y_0$ and $M^{-1}$ lie in $\Gamma^0(q)$, so $Y_M$ does. Write $Y_0=T^mE_0$ as in Remark \ref{rem:elliptic}; then $Y_M=T^mE_1$ with $E_1=ME_0M^{-1}$. The matrix $E_1$ has trace $0$, and $c_{E_1}>0$: the conjugacy class of $E_0$ in $\SL_2(\R)$ is connected, and $c$ does not vanish on it, since a matrix with $c=0$ has real eigenvalues, whereas $E_0$ has eigenvalues $\pm i$. Since $c_{Y_M}=c_{E_1}$ and $\tr (Y_M)=m\,c_{E_1}$, we get $Y_M\in\Yq$ with $m(Y_M)=m$. Finally,
\[
k(Y_M)=q\left(\eps(T^mMT^{-m})+\eps(Y_0)-\eps(M)\right)-(q-1)m=k(Y_0)+q\,\delta_m(M).
\]
\end{proof}

Proposition \ref{prop:coset} together with Proposition \ref{prop:values} thus shows that for each $Y_0 \in \Yq$, the values  $k(Y_0)+q\,\delta_m(H_m)$ all occur as numerators of normalized Dedekind sums.

\subsection{Base points}

We will now produce matrices as ``base points'' that will give a starting point for each of the residue classes of $\cA_q(r)$ in Lemma \ref{lem:allowed}. That is, we will construct matrices $Y \in \Yq$, which can then be translated by $\delta_m(H_m)$.

\begin{lemma}\label{lem:base}
For every $q\ge2$ and every unit $r$ modulo $q$ there is $Y\in\Yq$ with $m(Y)\equiv r\pmod q$.
\end{lemma}

\begin{proof}
Choose $d\ge1$ as an inverse of $r$ modulo $q$ and put $c=q(d^2+1)$. Then $\gcd(d,c)=1$. Taking $t=1$ in Theorem \ref{thm:G-denominator}, we get $S(d, c) = \frac{k}{q}$ for some $k \in \Z$ with $\gcd(k, q) = 1$. By Proposition \ref{prop:values}(ii) we get a $Y \in \Yq$ with $m(Y) \cdot d \equiv 1 \pmod q$, hence $m(Y) \equiv r \pmod q$.
\end{proof}

For odd non-square $q$ we need base points in both classes of Lemma \ref{lem:allowed}(ii). These come from Dedekind's congruence.

\begin{lemma}\label{lem:mod8}
Let $q$ be odd and not a square, and let $r$ be a unit modulo $q$. Then there are $Y_A,Y_B\in\Yq$ with $m(Y_A)\equiv m(Y_B)\equiv r\pmod q$ and $k(Y_A)-k(Y_B)\equiv 4\pmod 8$.
\end{lemma}

\begin{proof}
Since $q$ is not a square, $x\mapsto\jac xq$ is a non-trivial character modulo $q$. By the Chinese remainder theorem and Dirichlet's theorem there is a prime $p\equiv1\pmod 8$ with $\jac pq=-1$.

For $t\in\{1,p\}$, choose $d>0$ with
\[
d\equiv t\,r^{-1}\pmod q,\qquad d\equiv4\pmod 8,\qquad d^2\equiv-1\pmod t.
\]
This is possible by the Chinese remainder theorem, since $p\equiv1\pmod 4$. Put $u=(d^2+1)/t$ and $c=qu$. Then $\gcd(d,c)=1$, so $S(d,c)=k_t/q$ in lowest terms by Theorem \ref{thm:G-denominator}. Proposition \ref{prop:values}(ii) gives $Y_t\in\Yq$ with $m(Y_t)\equiv td^{-1}\equiv r \pmod q$ and $k(Y_t)=k_t$. It remains to show that $k(Y_1) - k(Y_p) \equiv 4 \pmod 8$.

First, we compute $k_t\bmod 8$. Since $d\equiv4\pmod 8$, we have $d^2+1\equiv1\pmod{16}$. Together with $t\equiv1\pmod 8$ this gives $u\equiv1\pmod 8$ and $c\equiv q\pmod 8$. By \ref{D5}, $u\,k_t=c\,S(d,c)\equiv q+1-2\jac dc\pmod 8$, and $u\equiv 1 \pmod 8$, so $$k_t\equiv q+1-2\jac dc \pmod 8.$$

Since $d$ is divisible by 4, but not by 8, write $d = 4d'$ with $d'$ odd and positive. We calculate $$\jac dc = \jac dq \jac du = \jac dq \jac 4u \jac {d'}u = \jac dq \jac {d'}u = \jac dq \jac u{d'}.$$

The last step is by quadratic reciprocity (since $u \equiv 1 \pmod 4$). As $ut = d^2 + 1\equiv 1 \pmod {d'}$, both $u$ and $t$ are coprime to $d'$ and thus $\jac u{d'} = \jac t{d'}$.

For $t = 1$, we have $\jac t{d'} = 1$. For $t = p$, since $p \equiv 1 \pmod 4$, quadratic reciprocity again gives $\jac p{d'} = \jac {d'}p = \jac {d}p$. But $d^2 \equiv -1 \pmod p$, so $d$ has order 4 in $(\Z / p\Z)^\times$.  Hence, $d^\frac{p - 1}{2} = 1$, since $8 \mid (p - 1)$. So $d$ is a square modulo $p$ and $\jac t{d'} = \jac dp = 1$.

Thus, we have $\jac dc = \jac dq = \jac tq\jac rq$ and \[
k_1\equiv q+1-2\jac rq \pmod 8,\qquad k_p\equiv q+1+2\jac rq\pmod 8.
\]

Hence $k_1-k_p\equiv-4\jac rq\equiv4\pmod 8$.
\end{proof}

\subsection{The reduction theorem}

With the framework in place, we will now reduce Girstmair's conjecture to a statement about the image of the homomorphism $\delta_m$ in (\ref{deltadef}).

\begin{theorem}\label{thm:reduction}
Let $q\ge2$. Suppose that for every $m$ coprime to $q$,
\begin{equation}\label{eq:star}
\delta_m(H_m)+\Nq\Z\ \supseteq\ \Lq\Z. \tag{$\star_q$}
\end{equation}
Then Girstmair's conjecture holds for $q$.
\end{theorem}

\begin{proof}
Suppose $\frac{k}{q}$ with $\gcd(k, q) = 1$ and $q \geq 2$ is the value of a normalized Dedekind sum. As Girstmair showed (see Theorem \ref{thm:G-necessary}), these values satisfy conditions (a) and (b) of Conjecture \ref{conj:G}.

So we need to show that if (\ref{eq:star}) holds, then for each $k \in \cA_q$ the number $k/q$ is also the value of a normalized Dedekind sum. So fix a $k \in \cA_q$ and pick $r \equiv k \pmod q$. We will show that there is a value $\frac{k'}{q}$ of a normalized Dedekind sum with $k' \equiv k \pmod{qN_q}$, which by Theorem \ref{thm:G-periodic} suffices.

If $q$ is even or an odd square, take $Y_0$ from Lemma \ref{lem:base}, which gives rise to the value $\frac{k(Y_0)}{q}$ of a normalized Dedekind sum. Its numerator $k(Y_0)$ lies in $\cA_q(r)$ by Proposition \ref{prop:values}. So $k(Y_0)\equiv k\pmod{q\Lq}$ by Lemma \ref{lem:allowed}(i) and in particular $k(Y_0)\equiv k\pmod{\Lq}$.

If $q$ is odd and not a square, take $Y_A,Y_B$ from Lemma \ref{lem:mod8}, which gives the values $\frac{k(Y_A)}{q}$, $\frac{k(Y_B)}{q}$ of normalized Dedekind sums. Both numerators lie in $\cA_q(r)$, and since $8\mid\Lq$ they are incongruent modulo $\Lq$. By Lemma \ref{lem:allowed}(ii), one of them, call it $Y_0$, satisfies $k(Y_0)\equiv k\pmod{\Lq}$.

In both cases $m=m(Y_0)\equiv r \pmod q$. Since $\gcd(q,\Nq)=1$ and $L_q \mid N_q$, hypothesis \eqref{eq:star} gives $q\,\delta_m(H_m)+\Nq\Z\supseteq \Lq\Z$. So there are $n_1, n_2 \in \Z$ and an $M\in H_m$ such that $k(Y_0) = k + n_1L_q = k - q \delta_m(M) + n_2 N_q$, i.e.\ $$k(Y_0)+q\,\delta_m(M)\equiv k\pmod{\Nq}.$$ By Proposition \ref{prop:coset} and Proposition \ref{prop:values}, $k'=k(Y_M)=k(Y_0)+q\delta_m(M)$ is the numerator of a value of a normalized Dedekind sum with denominator $q$. Moreover $k'\equiv m\equiv r\equiv k\pmod q$ and $k'\equiv k\pmod{\Nq}$. Hence $k'\equiv k\pmod{q\Nq}$.
\end{proof}

\begin{remark}\label{rem:star-necessary}
Conversely, Theorem \ref{thm:G-necessary} shows that $\delta_m(H_m)\subseteq \frac{\Lq}{2}\Z+\Nq\Z$ when $q$ is odd and not a square, and $\delta_m(H_m) \subseteq\Lq\Z+\Nq\Z = L_q\Z$ otherwise. So \eqref{eq:star} says that the image of $\delta_m$ is as large as the eta multiplier permits, up to the factor $2$ that Lemma \ref{lem:mod8} supplies. Numerically, $\delta_m(H_m)=\Lq\Z$ for every $q\le 60$ (with $m=1$), so Lemma \ref{lem:mod8} is really needed.
\end{remark}

\begin{example}\label{ex:q7}
Take $q=7$. The value $S(2,7)=6/7$ arises, as in Proposition \ref{prop:values}(ii), from $d=2$, $c=7$, $u=1$, $t=5$. With $m=6$ this gives
\[
Y_0=T^6\mat{-2}{-5}12=\mat4712,\qquad k(Y_0)=6.
\]
The matrix $M=\mat{92}{35}{21}{8}$ lies in $\Gamma(7)\subseteq H_6$, and Lemma \ref{lem:delta}(ii) gives $\delta_6(M)=-24$. Proposition \ref{prop:coset} then produces
\[
Y_M=\mat{16580}{-72653}{1597}{-6998},\qquad S(-6998,\,7\cdot1597)=S(4181,11179)=\frac{6-7\cdot24}{7}=-\frac{162}{7}.
\]
Since $\Lq=24$ for $q=7$, a single matrix with $\delta_m=\pm24$ already reaches every allowed class modulo $q\Nq$ that is congruent to $k(Y_0)$ modulo $7\cdot24$, namely the classes of $6$ and $174$ modulo $336$.
\end{example}

\section{Parabolic elements and Kural's theorem}\label{sec:kural}

The simplest elements of $H_m$ are the parabolic ones, and on them $\delta_m$ can be computed in closed form.

\begin{lemma}\label{lem:parabolic}
Let $x\in\Z$, let $m$ be coprime to $q$, and put
\[
P_x=\mat{1-qx}{qx^2}{-q}{1+qx}.
\]
Then $P_x\in H_m$ and
\[
\delta_m(P_x)=\gcd(x,q)^2-\gcd(x+m,q)^2.
\]
In particular, $P_0=\mat10{-q}1\in\Gamma(q)$ and $\delta_m(P_0)=q^2-1$.
\end{lemma}

\begin{proof}
For $\gamma=\mat{a}{b}{c}{d}\in\SL_2(\Z)$ and $n\in\Z$ one checks directly that
\begin{equation}\label{eq:conjT}
\gamma T^n\gamma^{-1}=\mat{1-nac}{na^2}{-nc^2}{1+nac}.
\end{equation}
By \ref{P2} with $B=A^{-1}$ we have $\Phi(A^{-1})=-\Phi(A)$. If $c\neq0$, then \ref{P2} and \ref{P3} give
\[
\Phi(\gamma T^n\gamma^{-1})=\Phi(\gamma)+\big(n-\Phi(\gamma)\big)-3\,\sgn\big(c\cdot(-c)\cdot(-nc^2)\big)=n-3\,\sgn(n).
\]
By \eqref{eq:conjT} with $(a,c)=(x,1)$ and $n=q$, we have $P_x=\gamma T^q\gamma^{-1}$ for $\gamma=\mat{x}{x-1}{1}{1}$, so $\Phi(P_x)=q-3$. Clearly $P_x\in\Gamma^0(q)$, and $T^mP_xT^{-m}=P_{x+m}\in\Gamma^0(q)$, so $P_x\in H_m$.

Let $g=\gcd(x,q)$ and choose $\gamma'\in\SL_2(\Z)$ with first column $(x/g,\,q/g)^{T}$. By \eqref{eq:conjT} with $n=g^2$,
\[
P_x'=D_q^{-1}P_xD_q=\mat{1-qx}{x^2}{-q^2}{1+qx}=\gamma'T^{g^2}\gamma'^{-1},
\]
so $\Phi(P_x')=g^2-3$ and $\eps(P_x)=q-g^2$. Applying this to $P_{x+m}=T^mP_xT^{-m}$ gives
$\delta_m(P_x)=\eps(P_{x+m})-\eps(P_x)=\gcd(x,q)^2-\gcd(x+m,q)^2$. For $x=0$ this is $q^2-1$, as $m$ is a unit.
\end{proof}

Since $m$ is a unit, $\gcd(x,q)$ and $\gcd(x+m,q)$ are coprime. Choosing $x$ suitably, Lemma \ref{lem:parabolic} produces the value $p^2-1$ for every prime $p\mid q$ if $q$ is odd, and for $p=2$ if $q$ is even. Define
\[
D(q)=\begin{cases}\gcd\{p^2-1:\ p\text{ prime},\ p\mid q\}, & q\text{ odd},\\ 3, & q \text{ even}.\end{cases}
\]

\begin{proposition}\label{prop:parabolic-image}
For every unit $m$ modulo $q$ we have $D(q)\in \delta_m(H_m)$.
\end{proposition}

\begin{proof}
Let $p\mid q$ be prime, with $p^e\,\|\,q$. If $q$ is odd, or if $p=2$, choose $x$ by the Chinese remainder theorem so that:
\begin{itemize}
\item $x\equiv p\pmod{p^e}$, so that $p$ divides $x$ exactly once if $e\ge2$, and $p\mid x$ if $e=1$;
\item $x\not\equiv 0$ and $x\not\equiv -m\pmod{\ell}$ for every prime $\ell\mid q$ with $\ell\ne p$.
\end{itemize}
The second condition can be met because every such $\ell$ is odd, hence $\ell\ge3$. Then $\gcd(x,q)=p$, and $\gcd(x+m,q)=1$ because $m$ is a unit. Lemma \ref{lem:parabolic} gives $p^2-1\in \delta_m(H_m)$.

For odd $q$, $\delta_m(H_m)$ is a group containing every $p^2-1$, so it contains their gcd $D(q)$. For even $q$ take $p=2$, which gives $3\in \delta_m(H_m)$.
\end{proof}

\begin{theorem}\label{thm:parabolic}
If $\gcd(D(q),\Nq)=\Lq$, then Girstmair's conjecture holds for $q$.
\end{theorem}

\begin{proof}
By Proposition \ref{prop:parabolic-image}, $\delta_m(H_m)+\Nq\Z\supseteq D(q)\Z+\Nq\Z=\gcd(D(q),\Nq)\Z$. Now apply Theorem \ref{thm:reduction}.
\end{proof}

The hypothesis of Theorem \ref{thm:parabolic} holds in the following cases, which include those treated by Kural.

\begin{corollary}\label{cor:parabolic}
Girstmair's conjecture holds in each of the following cases:
\begin{enumerate}[label=(\roman*)]
\item $q$ even \textup{(Kural \cite{Kural})};
\item $q$ odd and $3\mid q$;
\item $q$ odd and $5\mid q$.
\end{enumerate}
In particular it holds for all odd squares divisible by $3$ or $5$ \textup{(Kural \cite{Kural})}.
\end{corollary}

\begin{proof}
(i) $\Nq$ is odd and $\Lq=\gcd(3,\Nq)=\gcd(D(q),\Nq)$.

(ii) We have $D(q)\mid 8$ since $3^2-1=8$, and $8\mid D(q)$ since $8\mid p^2-1$ for every odd $p$, so $D(q)=8$. Moreover $3\nmid\Nq$ and $8\mid\Nq$, so $\gcd(8,\Nq)=8=\Lq$.

(iii) If $3\mid q$ we are in case (ii). Otherwise $24\mid p^2-1$ for every prime $p\ge5$, so $D(q)=24$ (using $5^2-1=24$), and $\gcd(24,\Nq)=24=\Lq$.
\end{proof}

\begin{remark}\label{rem:kural}
M. Kural \cite{Kural} writes numerators in the form $qS(a',b')=\lambda(a,t,t^*)+\Delta(at^*+j)$, using Girstmair's three-term decomposition. The first term depends on a ``base'' pair $(a,t)$ with $t\mid a^2+1$, and $\Delta(\ell)=(q^2-1)\ell+qS(\ell,q)$. He reduces the conjecture to the assertion that $\lambda \bmod (q^2-1)$ takes all values allowed by the necessary conditions (his Conjecture 3.1). He proves this assertion when $q$ has a prime factor $g$ with $\gcd(g^2-1,q^2-1)$ small, via the linear drift $f(a+mq)=f(a)+mq(g^2-1)$ of a function $f(a)$ that agrees with $\lambda(a,a^2+1,\cdot)$ modulo $q^2-1$.

In the present language, Kural's $\lambda$ modulo $q^2-1$ plays the role of the values of $\delta_m$ (the term $\Delta$ is absorbed by the choice of base point and of $m$), and his drift is Lemma \ref{lem:parabolic}. The pairs $(a,t)$ with $t\mid a^2+1$ are exactly the elliptic elements of Remark \ref{rem:elliptic}. Kural's restriction to \emph{squares} divisible by $3$ or $5$ comes from the classes modulo $8$: for non-squares the drift reaches only one of the two allowed classes, and Lemma \ref{lem:mod8} supplies the other.
\end{remark}

\begin{remark}\label{rem:obstruction}
Parabolic elements cannot settle all remaining cases. Every parabolic element of $\SL_2(\Z)$ is of the form $\pm M_vT^nM_v^{-1}$ with $n\neq0$, where $v=\binom xy\in\Z^2$ is primitive and $M_v\in\SL_2(\Z)$ is any matrix with first column $v$. Since $\delta_m(-P)=\delta_m(P)$, we may drop the sign. By \eqref{eq:conjT},
\[
P=M_vT^nM_v^{-1}=\mat{1-nxy}{nx^2}{-ny^2}{1+nxy},\qquad T^mPT^{-m}=M_{v'}T^nM_{v'}^{-1},\quad v'=\tbinom{x+my}{y}.
\]
Hence $P\in H_m$ if and only if $q$ divides both $nx^2$ and $n(x+my)^2$. No prime divisor of $q$ divides both $x$ and $x+my$: it would divide $my$, hence $y$, since $m$ is a unit, contradicting the primitivity of $v$. Therefore $q\mid n$.

Put $g=\gcd(x,q)$ and $g'=\gcd(x+my,q)$, which are coprime divisors of $q$. We claim
\begin{equation}\label{eq:delta-parabolic}
\delta_m(P)=\tfrac nq\,\big(g^2-g'^2\big).
\end{equation}
If $y=0$, then $P=T^n$, so $\delta_m(P)=0$, and $g=g'=1$. Let $y\neq0$. As in the proof of Lemma \ref{lem:parabolic}, $\Phi(P)=n-3\sgn(n)$. Moreover
\[
P'=\mat{1-nxy}{nx^2/q}{-qny^2}{1+nxy}=M_wT^{ng^2/q}M_w^{-1},\qquad w=\tbinom{x/g}{qy/g},
\]
where $w$ is primitive because $\gcd(x,qy)=\gcd(x,q)=g$, and $ng^2/q\in\Z$. So $\Phi(P')=\frac{ng^2}{q}-3\sgn(n)$ and $\eps(P)=\frac nq(q-g^2)$. The same computation with $v'$ in place of $v$ gives $\eps(T^mPT^{-m})=\frac nq(q-g'^2)$, and \eqref{eq:delta-parabolic} follows.

Let $\Pi_m\subseteq H_m$ be the subgroup generated by the parabolic elements of $H_m$. By \eqref{eq:delta-parabolic}, $\delta_m(\Pi_m)$ is contained in the subgroup of $\Z$ generated by the numbers $g^2-g'^2$, where $g,g'$ run over pairs of coprime divisors of $q$.
\begin{itemize}
\item Let $q=p^e$ with $p\ge7$ prime. Then one of $g,g'$ equals $1$ and the other is a power $p^j$, so $g^2-g'^2=\pm(p^{2j}-1)\in(p^2-1)\Z$. Since $p^2-1\mid\Nq$, we get $\delta_m(\Pi_m)+\Nq\Z\subseteq(p^2-1)\Z$. This does not contain $\Lq\Z=24\Z$, as $p^2-1\ge48$. So \eqref{eq:star} cannot be established with parabolic elements alone.
\item For every prime $q$ the only possible values are $0$ and $\pm\frac nq\,\Nq$, so every parabolic element of $H_m$ satisfies $\delta_m(P)\equiv0\pmod{\Nq}$.
\item The same failure occurs for some composite $q$ that is not covered by Corollary \ref{cor:parabolic}. For $q=119=7\cdot17$, the non-zero values of $g^2-g'^2$ are $\pm48$, $\pm240$, $\pm288$ and $\pm\Nq=\pm14160$. All of them are divisible by $48$, so $\delta_m(\Pi_m)+\Nq\Z\subseteq48\Z$, which does not contain $24\Z$.
\end{itemize}
The missing values must therefore come from hyperbolic elements of $H_m$, i.e.\ from closed geodesics. Sections \ref{sec:eta} and \ref{sec:proof} show that they exist without exhibiting any of them: instead of constructing matrices, we bound the image of $\delta_m$ on $\Gamma(q)$ through the Fourier expansion of a root of an eta quotient.
\end{remark}

\section{\texorpdfstring{The eta quotient behind $\delta_m$}{The eta quotient F\_m}}\label{sec:eta}

Let $N\ge3$. A \emph{modular unit} on $\Gamma(N)$ is a holomorphic function $u\colon\HH\to\C^\times$ such that $u(\gamma.z)=u(z)$ for all $\gamma\in\Gamma(N)$ and that $u$ is meromorphic at every cusp, i.e.\ for every $\gamma\in\SL_2(\Z)$, the function $u(\gamma.z)$, which is invariant under $z\mapsto z+N$, is a Laurent series with finitely many negative terms in $e(z/N)$. Equivalently, $u$ is a meromorphic function on the modular curve $X(N)$ whose zeros and poles lie at the cusps.

\subsection{\texorpdfstring{$\delta_m$ is the multiplier of $F_m$}{delta\_m is the multiplier of F\_m}}
Fix $q\ge3$ and an integer $m$ coprime to $q$. Define
\[
F_m(z)=\frac{\eta(z/q)}{\eta\big((z+m)/q\big)},\qquad
\log F_m(z)=\log\eta(z/q)-\log\eta\big((z+m)/q\big),
\]
with $\log\eta$ as in \ref{P5}.

\begin{proposition}\label{prop:multiplier}
For every $M\in H_m$ and every $z\in\HH$,
\[
\log F_m(M.z)-\log F_m(z)=\frac{\pi i}{12}\,\delta_m(M).
\]
In particular this holds for all $M\in\Gamma(q)$.
\end{proposition}

\begin{proof}
Since $\pm M$ act identically on $\HH$ and $\delta_m(-M)=\delta_m(-I)+\delta_m(M)=\delta_m(M)$ (note $T^m(-I)T^{-m}=-I$, so $\delta_m(-I)=0$), we may assume $c=c_M\ge0$. Write $M=\mat abcd$ and recall $R_{m, q}=\mat1{m/q}01$.

If $c=0$, then $M=\pm T^{n}$ with $q\mid n$, since $M\in\Gamma^0(q)$. We may assume $a = d = 1$. In that case both sides vanish: by \ref{P5}, each of the two terms of $\log F_m$ changes by $\pi i n/(12q)$, and $\delta_m(T^n)=\eps(T^n)-\eps(T^n)=0$.

Let $c>0$. Since $M'=D_q^{-1}MD_q$ and $D_q$ acts by $z\mapsto qz$, we have $M'.\frac{z}{q}=\frac{M.z}{q}$. Likewise $(R_{m, q}M' R_{m, q}^{-1}).\frac{z+m}{q}=\frac{M.z + m}{q}$. Thus,
\begin{align*}
    \log F_m(M.z) - \log F_m(z) &= \log \eta\left( M'.\frac{z}{q} \right) - \log \eta\left( (R_{m, q}M' R_{m, q}^{-1}).\frac{z+m}{q}\right) \\
    &-  \log \eta\left( \frac{z}{q} \right) +  \log \eta\left(\frac{z + m}{q} \right).
\end{align*}

Both $M'=\mat{a}{b/q}{qc}{d}$ and $R_{m, q}M' R_{m, q}^{-1}$ have lower-left entry $qc>0$. Their lower rows are $(qc,\,d)$ and $(qc,\,d-mc)$, so both automorphy factors, at $\frac{z}{q}$ and at $\frac{z+m}{q}$ respectively, equal $cz+d$. Applying \ref{P5} to both and subtracting, the terms $\frac12\log\frac{cz+d}{i}$ cancel. What remains is $\frac{\pi i}{12}\big(\Phi(M')-\Phi(R_{m, q}M' R_{m, q}^{-1})\big)$, which equals $\frac{\pi i}{12}\delta_m(M)$ by Lemma \ref{lem:delta}(i).
\end{proof}

So $F_m^{24}$ is invariant under $H_m$, and the question ``how large is the image of $\delta_m$?'' becomes a question about the $\Gamma(q)$-invariance of roots of $F_m^{24}$.

\subsection{\texorpdfstring{Roots of $F_m^{24}$}{Roots of F\_m\textasciicircum 24}}
To pass from multipliers to modular units, we need to control $F_m^{24}$ at the cusps.

\begin{lemma}\label{lem:F24-cusps}
The function $F_m^{24}(z)$ is $\Gamma(q)$-invariant. For every $\gamma\in\SL_2(\Z)$, $F_m^{24}(\gamma.z)$ is a constant times a quotient of two power series in fractional powers of $e(z)$, each with non-zero leading coefficient. In particular it is a Laurent series with finitely many negative terms in $e(z/q)$.
\end{lemma}

\begin{proof}
Write $\Delta(z) = \eta(z)^{24}$ and $j \left( \mat * * c d, z \right) = cz + d$ as usual. We have $\Delta(z/q)=\Delta(A_1.z)$ and $\Delta((z+m)/q)=\Delta(A_2.z)$, with $A_1=\mat100q$ and $A_2=\mat1m0q$.

Let $\gamma=\mat abcd\in\Gamma(q)$. A direct computation gives
\[
A_2\gamma A_2^{-1}=\mat{a+mc}{\big(b+md-m(a+mc)\big)/q}{qc}{d-mc}.
\]
Its upper-right entry is an integer, because $b\equiv c\equiv0$ and $a\equiv d\equiv1\pmod q$. So $A_2\gamma A_2^{-1}\in\SL_2(\Z)$; the case $m=0$ gives the same for $A_1$. Hence $\Delta(A_i\gamma.z)=\Delta\big((A_i\gamma A_i^{-1}).(A_i.z)\big)=(qc\,A_i.z+d-mc)^{12}\Delta(A_i.z)$, where $m$ is replaced by $0$ for $i=1$. In both cases $qc\,A_i.z+d-mc=cz+d$. So the automorphy factors agree, and $F_m^{24}(\gamma.z)=F_m^{24}(z)$. This proves that the function is $\Gamma(q)$-invariant.

Let $\sigma\in\SL_2(\Z)$. The integer matrix $A_i\sigma$ has determinant $q$, so we can write $A_i\sigma=\sigma_iB_i$ with $\sigma_i\in\SL_2(\Z)$ and $B_i=\mat{\alpha_i}{\beta_i}{0}{\delta_i}$, where $\alpha_i,\delta_i\ge1$, $\alpha_i\delta_i=q$ and $\beta_i\in\Z$ (the Hermite normal form).

Modularity of $\Delta$ gives $\Delta(A_i\sigma.z)=j(\sigma_i,B_i.z)^{12}\Delta(B_i.z)$. The cocycle relation
\[
j(\sigma_i,B_i.z)\,j(B_i,z)=j(A_i\sigma,z)=j(A_i,\sigma.z)\,j(\sigma,z)
\]
holds for real matrices of positive determinant. Here $j(B_i,z)=\delta_i$ and $j(A_i,\cdot)=q$ are constants. Hence
\[
F_m^{24}(\sigma.z)=\Big(\frac{\delta_2}{\delta_1}\Big)^{12}\frac{\Delta\big((\alpha_1z+\beta_1)/\delta_1\big)}{\Delta\big((\alpha_2z+\beta_2)/\delta_2\big)}.
\]
Each $\Delta\big((\alpha z+\beta)/\delta\big)=\sum_{n\ge1}\tau(n)\,e(n\beta/\delta)\,e(n\alpha z/\delta)$ is a power series in $e(z/\delta)$ with leading coefficient $e(\beta/\delta)\neq0$, and $\delta\mid q$. The quotient is therefore a Laurent series with finitely many negative terms in $e(z/q)$.
\end{proof}

\begin{lemma}\label{lem:kummer}
Suppose that $\delta_m(\Gamma(q))=g\Z$ with $g\ge1$. Then $W=\exp\big(\frac{24}{g}\log F_m\big)$ is a modular unit on $\Gamma(q)$ with $W^{g}=F_m^{24}$.
\end{lemma}

\begin{proof}
$W$ is holomorphic and nowhere zero on $\HH$. For $M\in\Gamma(q)$, Proposition \ref{prop:multiplier} shows that $\frac{24}{g}\log F_m$ changes by $\frac{24}{g}\cdot\frac{\pi i}{12}\delta_m(M)\in 2\pi i\Z$. So $W$ is $\Gamma(q)$-invariant.

It remains to check meromorphy at a cusp $\gamma.i\infty$ for $\gamma\in\SL_2(\Z)$. The function $W(\gamma.z)$ is invariant under $z\mapsto z+q$, because $\gamma T^q\gamma^{-1}\in\Gamma(q)$. So $W(\gamma.z)=h(e(z/q))$ for a function $h(t)$ holomorphic and nowhere zero on the punctured unit disc $0<|t|<1$; the cusp corresponds to $t\to0$. By Lemma \ref{lem:F24-cusps}, $h(e(z/q))^{g}=F_m^{24}(\gamma.z)$ is a Laurent series with finitely many negative terms in $e(z/q)$. Hence $|h(t)|\le C|t|^{-K}$ for some $C,K>0$ as $t\to0$. So $t^{K'}h(t)$ is bounded near $0$ for an integer $K'\ge K$, and $h$ is meromorphic at $0$ by Riemann's removable singularity theorem.
\end{proof}

\subsection{\texorpdfstring{The Fourier expansion of $F_m$}{The Fourier expansion of F\_m}}
Finally, we need the beginning of the Fourier expansion of $F_m$ at $i\infty$. Put $\zeta=e(1/q)$, $K=\Q(\zeta)$ with ring of integers $\cO_K=\Z[\zeta]$, and $t=e(z/q)$.

\begin{lemma}\label{lem:expansion}
We have $F_m(z)=e\big(-\frac{m}{24q}\big)A(t)$ with
\[
A(t)=\prod_{n\ge1}\frac{1-t^n}{1-\zeta^{mn}t^n}\in 1+(\zeta^m-1)\,t+t^2\cO_K[[t]].
\]
More precisely, $\log F_m(z)=-\frac{\pi i m}{12q}+\log A(t)$, where $\log A(t)=\sum_{n\ge1}\big(\log(1-t^n)-\log(1-\zeta^{mn}t^n)\big)\in(\zeta^m-1)\,t+t^2K[[t]]$ is the power series logarithm.
\end{lemma}

\begin{proof}
By \ref{P5}, $\log\eta(z/q)=\frac{\pi i z}{12q}+\sum_{n\ge1}\log(1-t^n)$ and $\log\eta\big((z+m)/q\big)=\frac{\pi i (z+m)}{12q}+\sum_{n\ge1}\log(1-\zeta^{mn}t^n)$, with principal logarithms. For $|x|<1$ the principal logarithm of $1-x$ is the power series $-\sum_{k\ge1}x^k/k$, so the difference is $-\frac{\pi i m}{12q}+\log A(t)$ with $\log A(t)$ as stated. Its linear term comes from $n=1$ and equals $-t+\zeta^m t$. Exponentiating gives the product formula. Expanding each factor $(1-\zeta^{mn}t^n)^{-1}$ as a geometric series shows that $A(t)\in\cO_K[[t]]$, and that the linear term of $A$ is $(\zeta^m-1)t$.
\end{proof}

\section{Proof of the Main Theorem}\label{sec:proof}

\subsection{Bounded denominators}
We use the following classical fact: modular functions for $\Gamma(N)$ whose Fourier coefficients at $i\infty$ are algebraic have bounded denominators. We include the short deduction from G. Shimura's theorem on integral bases.

\begin{lemma}\label{lem:bounded}
Let $N\ge3$, let $L$ be a number field, and let $u$ be a modular unit on $\Gamma(N)$ whose expansion at $i\infty$ lies in $L((t))$, $t=e(z/N)$. Then there is a non-zero $c\in\cO_L$ with $c\,u\in\cO_L((t))$.
\end{lemma}

\begin{proof}
Let $\Delta(z)=\eta(z)^{24}=t^N\prod_{n\ge1}(1-t^{Nn})^{24}$. At every cusp, $\Delta$ has order $N$ in the local parameter $e(z/N)$, while $u$ has finite order by definition. So for a sufficiently large integer $a$, the function $f=u\,\Delta^a$ is a cusp form of weight $12a$ on $\Gamma(N)$. By \cite[Thm. 3.52]{Shimura}, the space $S_{12a}(\Gamma(N))$ has a basis $f_1,\dots,f_r$ whose Fourier coefficients in $t$ are rational integers. Since the $f_i$ are linearly independent, there are exponents $n_1,\dots,n_r$ such that the matrix $B=\big(a_{n_j}(f_i)\big)_{i,j}\in\Z^{r\times r}$ is invertible. Write $f=\sum_i\lambda_if_i$ with $\lambda_i\in\C$. Comparing the coefficients at $t^{n_1},\dots,t^{n_r}$, whose values for $f$ lie in $L$, shows $\lambda_i\in L$. Choose a non-zero $c\in\cO_L$ with $c\lambda_i\in\cO_L$ for all $i$, which yields $c f\in\cO_L[[t]]$. Finally, $\Delta^{-a}=t^{-Na}\prod_{n\ge1}(1-t^{Nn})^{-24a}\in t^{-Na}\Z[[t]]$, so $c\,u=cf\,\Delta^{-a}\in\cO_L((t))$.
\end{proof}

\begin{lemma}\label{lem:gauss}
Let $L$ be a number field, $\mathfrak p$ a non-zero prime of $\cO_L$ and $\cO_{\mathfrak p}$ the localization of $\cO_L$ at $\mathfrak p$. Let $h\in L[[t]]$ be a power series whose coefficients have $\mathfrak p$-adic valuations bounded from below. If $h^n\in\cO_{\mathfrak p}[[t]]$ for some integer $n\ge1$, then $h\in\cO_{\mathfrak p}[[t]]$.
\end{lemma}

\begin{proof}
We may assume $h\ne0$. Let $a$ be the minimum of the $\mathfrak p$-adic valuations of the coefficients of $h$, and let $\pi\in\cO_{\mathfrak p}$ be a uniformizer. Then $h=\pi^ah_0$ with $h_0\in\cO_{\mathfrak p}[[t]]$ whose reduction $\bar h_0$ modulo $\mathfrak p$ is non-zero. Since $(\cO_{\mathfrak p}/\mathfrak p)[[t]]$ is an integral domain, $\bar h_0^{\,n}\neq0$. Hence the minimum valuation of the coefficients of $h^n=\pi^{na}h_0^n$ is $na$. Since $h^n$ is integral, $na\ge0$, so $a\ge0$.
\end{proof}

\subsection{The image of the multiplier}
We can now show that the image of $\delta_m$ on $\Gamma(q)$ is as large as required. The idea is to apply the two lemmas to a root of $F_m^{24}$ and to look at its first Fourier coefficient.

\begin{theorem}\label{thm:image}
Let $q\ge3$ and let $m$ be a unit modulo $q$. Then $\delta_m(\Gamma(q))=g\Z$ for a positive divisor $g$ of $\Lq$. In particular, condition \eqref{eq:star} holds for $q$.
\end{theorem}

\begin{proof}
Since $\delta_m(\Gamma(q))$ is a subgroup of $\Z$, there is a unique integer $g\ge0$ with $\delta_m(\Gamma(q))=g\Z$. By Lemma \ref{lem:parabolic}, $P_0\in\Gamma(q)$ and $\delta_m(P_0)=q^2-1\neq0$. Hence $g\neq0$, i.e.\ $g\ge1$, and $g\mid q^2-1$. In particular, $g$ is coprime to $q$.

By Lemma \ref{lem:kummer}, $W=\exp\big(\frac{24}{g}\log F_m\big)$ is a modular unit on $\Gamma(q)$. By Lemma \ref{lem:expansion},
\[
W(z)=e\Big(-\frac{m}{gq}\Big)\,h(t),\qquad h(t)=\exp\Big(\frac{24}{g}\log A(t)\Big)\in1+\frac{24}{g}(\zeta^m-1)\,t+t^2K[[t]].
\]
Thus $h$ is a constant multiple of $W$, hence a modular unit on $\Gamma(q)$, and its expansion at $i\infty$ lies in $K[[t]]$. By Lemma \ref{lem:bounded}, the coefficients of $h$ have bounded denominators. Moreover $h^g=\exp\big(24\log A(t)\big)=A(t)^{24}\in\cO_K[[t]]$ by Lemma \ref{lem:expansion}. Lemma \ref{lem:gauss} therefore gives $h\in\cO_{\mathfrak p}[[t]]$ for every non-zero prime $\mathfrak p$ of $\cO_K$. In particular, the coefficient of $t$ is integral:
\[
\frac{24}{g}\,(\zeta^m-1)\in\cO_K.
\]
Let $\ell$ be a prime dividing $g$, and let $\mathfrak p$ be a prime of $\cO_K$ above $\ell$. Since $m$ is coprime to $q$, $\zeta^m$ is a primitive $q$-th root of unity, so $\prod_{j=1}^{q-1}(1-\zeta^{mj})=q$ and $1-\zeta^m$ divides $q$ in $\cO_K$. As $\ell\nmid q$, the element $\zeta^m-1$ is a unit at $\mathfrak p$. Hence $\frac{24}{g}$ is integral at $\mathfrak p$, i.e.\ $v_\ell(g)\le v_\ell(24)$. This holds for every prime $\ell\mid g$, so $g\mid24$. Together with $g\mid q^2-1$ we get $g\mid\gcd(24,q^2-1)=\Lq$.

Finally, $\Gamma(q)\subseteq H_m$ gives $\delta_m(H_m)\supseteq g\Z\supseteq\Lq\Z$, which implies \eqref{eq:star}.
\end{proof}

\begin{remark}\label{rem:m}
By Lemma \ref{lem:expansion}, the Fourier coefficients of $e(\frac{m}{24q})F_m$ are obtained from those of $e(\frac{1}{24q})F_1$ by applying the automorphism $\zeta\mapsto\zeta^m$ of $K$; so the proof of Theorem \ref{thm:image} for general $m$ is the Galois conjugate of the proof for $m=1$. 
\end{remark}

Together with the reduction theorem, Theorem \ref{thm:image} proves the Main Theorem.

\begin{proof}[Proof of the Main Theorem]
Let $q\ge2$. If $q=2$, the conjecture holds by Corollary \ref{cor:parabolic}(i). If $q\ge3$, Theorem \ref{thm:image} gives \eqref{eq:star}, and Theorem \ref{thm:reduction} gives the conjecture.
\end{proof}

\newpage

\section*{Declaration on the use of AI tools}
During the development of this work and the preparation of the manuscript, the author used large language models as AI-assisted research tools. The tools were used to explore and refine proof strategies, generate examples, review the literature, suggest arguments, examine mathematical calculations, and critically review successive versions of the proofs. The paper was reviewed with an LLM to detect any inconsistencies in the argument. The author evaluated and revised the AI-assisted suggestions incorporated into the manuscript and takes full responsibility for the mathematical content, the correctness of the arguments, and the accuracy of the references.

\end{document}